\documentclass[3p,10pt]{elsarticle}

\usepackage{latexsym,epsf,amssymb,amsthm,amsfonts,multicol,makeidx}
\usepackage[utf8]{inputenc}
\usepackage{color}
\usepackage{colortbl,xcolor}
\usepackage{cancel}
\usepackage{epsfig}
\usepackage{booktabs,siunitx}
\usepackage[normalem]{ulem}

\usepackage{amsmath}
\usepackage{dsfont,upgreek}
\usepackage{relsize}

\usepackage{multicol}
\usepackage{multirow}

\usepackage{tikz}
\usepackage{pgfplots}
\usepackage{mathrsfs}
\usetikzlibrary{arrows}
\usetikzlibrary[patterns]

\def\bigo{{\cal O}}
\def\doubleone{ 1 \kern-.224em \hbox{\rm l}}
\def\iu{{\rm i}}
\def\e{{\rm e}}
\def\d{{\rm d}}

\def\bigo{{\cal O}}
\def\doubleone{ 1 \kern-.224em \hbox{\rm l}}
\def\iu{{\rm i}}
\def\e{{\rm e}}
\def\d{{\rm d}}

\newcommand{\C}{\mathbb C}

\newcommand{\bq}{\begin{equation}}
\newcommand{\eq}{\end{equation}}

\newcommand{\CC}{{\rm
C}\kern-5.5pt\rule[.1pt]{.4pt}{1.5ex}\hspace{.5em}} 

\newtheorem{theorem}{Theorem}
\newtheorem{lemma}{Lemma}

\begin{document}

\begin{frontmatter}

\title
{On fourth-order space discretizations for parabolic problems}

\author[Lag]{S. Gonz\'{a}lez-Pinto \fnref{aut1}}
\author[Swi]{E. Hairer \fnref{aut2}} \author[Lag]{D. Hern\'{a}ndez-Abreu \fnref{aut1} }

\fntext[aut1]{This work has been partially supported by the Spanish Projects PID2022-141385NB-I00  and PID2025-173690NB-I00 of Ministerio de Ciencia e Innovaci\'on.}

\cortext[cor1]{Corresponding author: D. Hern\'{a}ndez-Abreu (dhabreu\symbol{'100}ull.edu.es).}

\baselineskip=0.9\normalbaselineskip
\vspace{-3pt}

\address[Lag]{{ \footnotesize Departamento de An\'{a}lisis Matem\'{a}tico and
 IMAULL. Universidad de
La Laguna.\\ 38200, La Laguna, Spain 
(spinto\symbol{'100}ull.edu.es, dhabreu\symbol{'100}ull.edu.es).}}

\address[Swi]{ { \footnotesize  Université de Genève,
Section de mathématiques, Genève,  Switzerland, 
(ernst.hairer\symbol{'100}unige.ch).}} 

\begin{abstract}
The present work considers a fourth order space discretization based on central differences on  hyper-rectangular domains for
initial value parabolic problems  subject to time dependent Dirichlet boundary conditions.
Combined with the method of lines it greatly reduces the computational cost of the time integration, because the resulting system
of ordinary differential equations uses far fewer space grid-points than for the standard second order central differences
to get the same accuracy in space discretization.   
\end{abstract}


\end{frontmatter}

\section{Introduction}
\label{sect:intro}

Finite difference methods constitute one of the most classical and widely used approaches to the numerical solution of time-dependent partial differential equations. In particular, for parabolic problems, their simplicity, computational efficiency, and suitability for structured spatial grids make them an attractive alternative to finite element and spectral methods. Although standard second-order centered finite difference approximations provide satisfactory results in many applications, higher-order spatial discretizations are of considerable interest when accurate numerical solutions are required without substantially increasing the number of spatial grid points.

For second-order differential operators, fourth-order spatial accuracy can be achieved on uniform grids by means of the classical five-point centered finite difference formula
\begin{equation*}
u''(x_j)\approx\frac{1}{12h^2}\Bigl(-u(x_{j-2})+16u(x_{j-1})
-30u(x_j)+16u(x_{j+1})-u(x_{j+2})\Bigr).
\end{equation*}
However, the application of this formula to initial-boundary value problems presents difficulties at grid points adjacent to the boundary, where the stencil involves values outside the computational domain. Several approaches can be used to overcome this difficulty, including one-sided finite difference formulas, extrapolation techniques, ghost-point procedures, compact approximations, and suitable modifications of the interior discretization near the boundary.

An important issue in the design of high-order finite difference methods is whether the local order of consistency near the boundary can be reduced without deteriorating the global order of convergence. 
The recovery of accuracy lost through lower-order numerical boundary approximations has been extensively investigated in the literature. For second-order parabolic problems with Dirichlet boundary conditions, Gustafsson \cite{G81} established that two orders of accuracy can be recovered under suitable algebraic conditions. Sv\"ard and Nordstr\"om \cite{SN06} subsequently extended this result to more general boundary conditions under appropriate pointwise stability assumptions. More recently, Sv\"ard and Nordstr\"om \cite{SN19} established a general convergence rate of $\min(p,r+q)$, where $p$ and $r$ denote the orders of the interior and boundary truncation errors, respectively, and $q$ is the order of the principal spatial differential operator. In contrast to these general convergence analyses where some stability properties or energy assumptions are made, the main distinction between our results and those of Gustafsson \cite{G75,G81} and Svärd and Nordström  \cite{SN06,SN19} is not the recovery of two orders of accuracy at the boundary, which is already known, but rather the norm in which convergence is established, the specific  stability analysis of the discrete operator, and the mathematical techniques employed in the convergence analysis. The present work focuses on "logarithmic norms" to show stability on the Euclidean norm and on uniform sectorial resolvent estimates for the case of the discrete Maximum norm for a particular class of fourth-order finite difference discretizations, together with a direct analysis of localized boundary truncation errors. We also provide a general result that reduces the convergence   analysis of parabolic problems with Dirichlet BCs to  the case of Homogeneous BCs. 

We consider parabolic differential equations on the $d$-dimensional hypercube $\Omega = (0,1)\times \ldots
\times (0,1)$, and we denote the space variable by $\vec x = (x_1,\ldots , x_d)$.
With an initial function $u_0(\vec x)$ and Dirichlet boundary conditions the problem is given by
\begin{equation}\label{eq-diff1D}
\begin{array}{ll}
\hbox{\rm (PDE)} & 
 u_t(\vec x,t)=  \sum_{k=1}^d\partial_{x_kx_k}u(\vec x,t) + r(\vec x,t), \quad  \vec x \in \Omega   , \quad t \in I^*=(0,t^*], \\[1mm]
 \hbox{\rm (BCs)} & 
 u(\vec x,t)=\beta(\vec x,t), \quad \vec x \in \partial \Omega , \quad t \in I^*,\\[1mm]
(IC) & u(\vec x,0)=u_0 (\vec x), \quad \vec x \in  \Omega .
\end{array}
\end{equation}
For a numerical treatment by the method of lines we consider a Cartesian grid 
$\vec x_{\vec j} = \bigl( x_{j_1}^{(1)}, \ldots , x_{j_d}^{(d)}\bigr) $
for $j_k= 0,1,\ldots , m_k+1$.
The components of the equidistant grid points are $x_{j_k}^{(k)} = j_k h_k$ with $h_k=1/(m_k +1)$.
For a multi-index $\vec j =(j_1,\ldots , j_d)$ with $j_k=1,\ldots , m_k$,
and a space discretization $\partial_{x_kx_k}^{(h)} v_{\vec j}$
we consider
\begin{equation}\label{eq-diff1Dnum} 
\begin{array}{l}\dot v_{\vec j}(t)= \sum_{k=1}^d \partial_{x_kx_k}^{(h)} v_{\vec j}(t)  + r_{\vec j}(t), 
\quad \vec x_{\vec j} \in \Omega , \quad t\in I^*,
\\[1mm]
 v_{\vec j}(t)=\beta(\vec x_{\vec j},t), \quad   \vec x_{\vec j} \in \partial\Omega , \quad t\in I^*,\\[1mm]
v_{\vec j}(0)=u_0(\vec x_{\vec j} ),  \quad \vec x_{\vec j} \in \Omega 
\end{array} 
\end{equation}
where  $   r_{\vec j}(t)=r(\vec x_{\vec j},t) $ and the approximation to the solution is
$   v_{\vec j}(t)\approx  u(\vec x_{\vec j},t) $.
In this paper we consider the standard fourth order symmetric finite difference approximation
\cite[p.\,65]{HV-2003}, \cite[Ch.\,7]{Iserle-1996}. With the short-hand notation
$v_{j,\cdot} =v_{\vec j}$, where $j_k=j$ and $j_l$ takes some fixed values for $l\ne k$, it is given by
\begin{equation}\label{fourthcentral}
\partial_{x_kx_k}^{(h)} v_{j,\cdot}=\frac{1}{12 h_k^2}\Big(-(v_{j-2,\cdot}+v_{j+2,\cdot}) + 
16(v_{j-1,\cdot}+v_{j+1, \cdot}) - 30\:v_{j,\cdot} \Big), \qquad 2\le j \le m_k-1 .
\end{equation}
The values $v_{0,\cdot} $ and $v_{m_k+1, \cdot}$ are given by the
Dirichlet boundary conditions. We still have to
give formulas for $v_{1,\cdot}(t)$ and $v_{m_k,\cdot }(t)$. A standard approach is to use one-sided differences such as \cite[Ch.\,6.5]{IsaKel-1966}
\begin{equation}\label{fourthonesided}
\partial_{x_kx_k}^{(h)} v_{1,\cdot }=\frac{1}{12 h_k^2}\Big(10 \,v_{0,\cdot } - 15\,v_{1,\cdot }  - 4\,v_{2,\cdot } 
+ 14 \,v_{3,\cdot }  - 6\,v_{4,\cdot }  + v_{5,\cdot }  \Big) ,
\end{equation}
and a symmetrized formula for $\partial_{x_kx_k}^{(h)} v_{m_k,\cdot }$.  This gives $\bigo (h_k^4)$ approximations to the second derivative at $x_{\vec j}$ for $j_k=1$ and $j_k={m_k}$.

The main idea of the present work is to use the simple approximation
\begin{equation}\label{secondcentral}
\partial_{x_kx_k}^{(h)} v_{1,\cdot} =  \frac{1}{h_k^2}\Bigl(v_{0,\cdot}-2\:v_{1,\cdot} + v_{2,\cdot} \Bigr)
\end{equation}
instead of \eqref{fourthonesided}, and a corresponding formula for $\partial_{x_kx_k}^{(h)} v_{m_k,\cdot}$.
Although it is only of second order, we shall show that 
in combination with \eqref{fourthcentral}  behaves like a fourth order
discretization when used in a method of lines approach for parabolic problems. This approach
is somewhat simpler than (\ref{fourthonesided}) and gives some advantage mainly for multi-dimensional problems.

The rest of the paper is organized as follows. In Section~\ref{sect:main} we state the main results  which apply to both the weighted Euclidean  and Maximum  norms, in Section~\ref{sect:numerical} we illustrate the convergence theory with some numerical examples. The following sections are devoted to the proofs on the main results. In section~\ref{sect:reduction} we prove theorem ~\ref{thm:reduct}, in Section ~\ref{sect:conv-Euclid} we show the convergence in the weighted Euclidean norm and  in Section  \ref{sect:conv-max} the convergence for the Maximum norm. Additionally,  a sectorial resolvent bound  is provided in the last case.

\section{Main results}
\label{sect:main}

We aim  at studying the error introduced by replacing the second space derivatives in
\eqref{eq-diff1D} by a space discretization to obtain \eqref{eq-diff1Dnum}. If $u( x_{j_1}^{(1)}, \ldots , x_{j_d}^{(d)},t)$
and $v_{(j_1,\ldots ,j_d)} (t)$ are the solutions of \eqref{eq-diff1D} and \eqref{eq-diff1Dnum}, respectively,
we denote by
\begin{equation}\label{errorE}
E_{(j_1,\ldots ,j_d)} (t) = v_{(j_1,\ldots ,j_d)}  (t) - u( x_{j_1}^{(1)}, \ldots , x_{j_d}^{(d)},t)
\end{equation}
the global error at the grid point $\bigl(x_{j_1}^{(1)}, \ldots , x_{j_d}^{(d)}\bigr)$ as a function of time $t$.
We collect these errors in a vector
\[
E(t) = \Big\{ E_{(j_1,\ldots , j_d)} (t)\,\Big| ~ k=1,\ldots d,~~ j_k = 1,\ldots , m_k \Big\}
\]
of dimension $m=m_1 \cdots m_d$. The  weighted Euclidean norm of this vector is given by
(with $h_k = 1/(m_k+1)$)
\[
\big\| E(t) \big\|_2 =  \sqrt{h_1 \cdots h_d
\sum_{j_1=1}^{m_1} \cdots \sum_{j_d=1}^{m_d}  \big| E_{(j_1,\ldots , j_d)} (t) \big|^2 } .
\]

\begin{theorem}[\bf 4-th order convergence in the  weighted Euclidean norm]\label{thm:conv-Euclid}
Consider the problem \eqref{eq-diff1D} with time-dependent Dirichlet boundary conditions, and assume that
its solution is $u\in C^{8,1}(\overline{\Omega}\times [0,t^*])$.
For the space discretization \eqref{fourthcentral}-\eqref{secondcentral} the global error then satisfies
\[
\big\| E(t) \big\|_2  \le C h^4 ,
\]
where $h= \max_{k=1,\ldots ,d} h_k $ with $h_k = 1 /(m_k+1)$. The constant $C$ depends on time $t$ but is
independent of the space discretization.
\end{theorem}

We also consider the maximum norm
\[
\big\| E(t) \big\|_\infty =  ~
\max_{j_1=1}^{m_1} ~\cdots ~\max_{j_d=1}^{m_d}  \big| E_{(j_1,\ldots , j_d)} (t) \big|  
\]
and have a similar result.

\begin{theorem}[\bf 4-th order convergence in the maximum norm]\label{thm:conv-max}
Consider the problem \eqref{eq-diff1D} with time-dependent Dirichlet boundary conditions, and assume that
its solution is  $u\in C^{8,1}(\overline{\Omega}\times [0,t^*])$.
For the space discretization \eqref{fourthcentral}-\eqref{secondcentral} the global error then satisfies
\[
\big\| E(t) \big\|_\infty  \le C h^4 ,
\]
where $h= \max_{k=1,\ldots ,d} h_k $ with $h_k = 1 /(m_k+1)$. The constant $C$ depends on time $t$ but is
independent of the space discretization.
\end{theorem}

The statement of both theorems is valid for general time-dependent Dirichlet boundary conditions. The following result
states that for their proof it suffices to consider homogeneous Dirichlet boundary conditions
$\beta (\vec x_{\vec j},t ) = 0$.

\begin{theorem}\label{thm:reduct}
Consider the parabolic differential equation \eqref{eq-diff1D} and choose either the  weighted Euclidean or the maximum norm.
Assume that\\[1mm]
$\phantom{aa}\bullet\quad$the space discretizations $\partial_{x_kx_k}^{(h)}$
are of order $2$ at least (for $k=1,\ldots , d)$;\\
$\phantom{aa}\bullet\quad$the error is $\bigo (h^p)$ for problems with time-dependent boundary conditions
in dimensions $\le d-1$;\\
$\phantom{aa}\bullet\quad$the error is $\bigo (h^p)$ for problems with homogeneous boundary conditions
in dimension $d$.\\[1mm]
Then, the error is $\bigo (h^p)$ for problems with time-dependent boundary conditions in dimension $d$.
\end{theorem}

Remark that Theorem~\ref{thm:reduct} can be applied to both space discretizations,
\eqref{fourthcentral}-\eqref{secondcentral} and \eqref{fourthcentral}-\eqref{fourthonesided}.
The statements of Theorems~\ref{thm:conv-Euclid} and \ref{thm:conv-max} are also true for
the space discretization \eqref{fourthcentral}-\eqref{fourthonesided}, but we give detailed proofs
only for the discretization \eqref{fourthcentral}-\eqref{secondcentral}.
\bigskip

\section{Numerical experiments}
\label{sect:numerical}

In this section we illustrate Theorems \ref{thm:conv-Euclid} and \ref{thm:conv-max} by numerical experiments in $d=1$ and $d=2$ space dimensions. In all experiments the source term is $r(\vec x,t)=0$, and we take $m_1=\ldots=m_d=m$ interior grid points in each space direction, so that $h_k = 1/(m+1)$ and the semi-discrete system has
$m^d$ unknowns. We compare the two space discretizations discussed in this paper:
\begin{itemize}
\item \emph{Discretization A}: the fourth order central formula \eqref{fourthcentral} combined with the fourth order one-sided formula \eqref{fourthonesided} (and its symmetrized counterpart) near the boundary;
\item \emph{Discretization B}: the fourth order central formula \eqref{fourthcentral} combined with the second order formula \eqref{secondcentral} (and its counterpart for $j_k=m_k$) near the boundary.
\end{itemize}

We consider two test problems, both posed on $\Omega=(0,1)^d$:

\begin{itemize}
\item \emph{Example 1 (time-dependent Dirichlet conditions)}.
The exact solution is $u(\vec x,t) =  \e^{-dt}\prod_{k=1}^d \cos(x_k),$
which satisfies the PDE with $r\equiv 0$. The initial function $u_0$ and the
boundary function $\beta$ are taken from this solution, so that the boundary values depend on time. This example corresponds to the general situation of
Theorems \ref{thm:conv-Euclid} and \ref{thm:conv-max}.

\item \emph{Example 2 (homogeneous Dirichlet conditions).}
Here $u_0(\vec x)=1$ for $\vec x\in\Omega$ and $\beta(\vec x,t)=0$ on $\partial\Omega$.
This is the homogeneous setting to which the proofs are reduced by
Theorem \ref{thm:reduct}. For $d=1$ the exact solution is given by the Fourier series $u(x,t)=\sum_{n\ \mathrm{odd}} \frac{4}{n\pi}\,\sin(n\pi x)\,\e^{-n^2\pi^2 t},$ and for $d=2$ it is the product $u(x,t)\,u(y,t)$ of two one-dimensional solutions. The series was truncated at a level where the neglected terms are below the machine
precision $\texttt{eps}\approx 2.22\cdot 10^{-16}$. Note that the initial function is not compatible with the boundary values, so the
exact solution is not smooth at $t=0$.
\end{itemize}

The semi-discrete systems \eqref{eq-diff1Dnum} were solved with the Matlab
solver \texttt{ode15s} using $\texttt{atol}=\texttt{rtol}=10^{-15}$, so that the time integration error is negligible and the reported errors are due to the space discretization only. We report the global errors $\|E(t^*)\|_2$
(weighted Euclidean norm, as defined in Section \ref{sect:main}) and
$\|E(t^*)\|_\infty$ at $t^*=0.1$. The estimated order of convergence (EOC) is
\[
\mathrm{EOC}
\;=\;
\frac{\log\Bigl(\|E(t^*)_{|m}\|\,/\,\|E(t^*)_{|2m}\|\Bigr)}{\log\bigl(h_m/h_{2m}\bigr)}
\;=\;
\frac{\log\Bigl(\|E(t^*)_{|m}\|\,/\,\|E(t^*)_{|2m}\|\Bigr)}{\log\bigl((2m+1)/(m+1)\bigr)},
\]
where $E(t^*)_{|m}$ denotes the error obtained with $m$ interior points per
direction, and the same formula is used for both norms. In the tables, the EOC in the row of $m$ is computed from the errors for $m/2$ and $m$. The results for Example 1 are given in Tables \ref{tab:ex1-1d} ($d=1$) and
\ref{tab:ex1-2d} ($d=2$), and those for Example 2 in Tables \ref{tab:ex2-1d}
($d=1$) and \ref{tab:ex2-2d} ($d=2$).

\begin{table}[h!]
\centering
\begin{tabular}{rcccc}
\toprule
$m$ & $\|E(t^*)\|_2$ & EOC & $\|E(t^*)\|_\infty$ & EOC \\
\midrule
\multicolumn{5}{c}{\textbf{A: 4th-order central + 4th-order boundary}}\\
\midrule
5 & \num{7.432e-07} & -- & \num{1.102e-06} & -- \\
10 & \num{1.511e-08} & 6.43 & \num{2.657e-08} & 6.15 \\
20 & \num{2.098e-09} & 3.05 & \num{3.049e-09} & 3.35 \\
40 & \num{1.723e-10} & 3.74 & \num{2.377e-10} & 3.81 \\
80 & \num{1.165e-11} & 3.96 & \num{1.586e-11} & 3.98 \\
160 & \num{1.830e-13} & 6.05 & \num{2.528e-13} & 6.03 \\
\midrule
\multicolumn{5}{c}{\textbf{B: 4th-order central + 2nd-order boundary}} \\
\midrule
5 & \num{3.376e-05} & -- & \num{4.655e-05} & -- \\
10 & \num{3.232e-06} & 3.87 & \num{4.763e-06} & 3.76 \\
20 & \num{2.532e-07} & 3.94 & \num{3.871e-07} & 3.88 \\
40 & \num{1.778e-08} & 3.97 & \num{2.867e-08} & 3.89 \\
80 & \num{1.179e-09} & 3.99 & \num{1.952e-09} & 3.95 \\
160 & \num{7.543e-11} & 4.00 & \num{1.273e-10} & 3.97 \\
\bottomrule
\end{tabular}
\caption{Example 1, $d=1$: $u(x,t)= \e^{-t}\cos(x)$. Global errors at $t^*=0.1$ and estimated orders of convergence.}
\label{tab:ex1-1d}
\end{table}

\begin{table}[h!]
\centering
\begin{tabular}{rcccc}
\toprule
$m$ & $\|E(t^*)\|_2$ & EOC & $\|E(t^*)\|_\infty$ & EOC \\
\midrule
\multicolumn{5}{c}{\textbf{A: 4th-order central + 4th-order boundary}} \\
\midrule
5 & \num{7.204e-07} & -- & \num{1.230e-06} & -- \\
10 & \num{1.410e-08} & 6.49 & \num{3.264e-08} & 5.99 \\
20 & \num{2.066e-09} & 2.97 & \num{4.063e-09} & 3.22 \\
40 & \num{1.706e-10} & 3.73 & \num{3.141e-10} & 3.83 \\
80 & \num{1.155e-11} & 3.95 & \num{2.093e-11} & 3.98 \\
160 & \num{1.601e-13} & 6.23 & \num{2.917e-13} & 6.22 \\
\midrule
\multicolumn{5}{c}{\textbf{B: 4th-order central + 2nd-order boundary}} \\
\midrule
5 & \num{3.307e-05} & -- & \num{5.015e-05} & -- \\
10 & \num{3.209e-06} & 3.85 & \num{4.951e-06} & 3.82 \\
20 & \num{2.531e-07} & 3.93 & \num{3.982e-07} & 3.90 \\
40 & \num{1.784e-08} & 3.96 & \num{2.794e-08} & 3.97 \\
80 & \num{1.185e-09} & 3.98 & \num{1.843e-09} & 3.99 \\
160 & \num{7.592e-11} & 4.00 & \num{1.184e-10} & 4.00 \\
\bottomrule
\end{tabular}
\caption{Example 1, $d=2$: $u(x,y,t)= \e^{-2t}\cos(x)\cos(y)$. Global errors at $t^*=0.1$ and estimated orders of convergence.}
\label{tab:ex1-2d}
\end{table}

\begin{table}[h!]
\centering
\begin{tabular}{rcccc}
\toprule
$m$ & $\|E(t^*)\|_2$ & EOC & $\|E(t^*)\|_\infty$ & EOC \\
\midrule
\multicolumn{5}{c}{\textbf{A: 4th-order central + 4th-order boundary}} \\
\midrule
5 & \num{5.847e-04} & -- & \num{9.626e-04} & -- \\
10 & \num{1.961e-05} & 5.60 & \num{2.261e-05} & 6.19 \\
20 & \num{2.007e-06} & 3.53 & \num{2.827e-06} & 3.22 \\
40 & \num{1.351e-07} & 4.03 & \num{2.008e-07} & 3.95 \\
80 & \num{8.668e-09} & 4.03 & \num{1.302e-08} & 4.02 \\
160 & \num{5.510e-10} & 4.01 & \num{8.300e-10} & 4.01 \\
\midrule
\multicolumn{5}{c}{\textbf{B: 4th-order central + 2nd-order boundary}} \\
\midrule
5 & \num{8.297e-04} & -- & \num{1.208e-03} & -- \\
10 & \num{1.266e-04} & 3.10 & \num{1.408e-04} & 3.55 \\
20 & \num{1.190e-05} & 3.66 & \num{1.490e-05} & 3.47 \\
40 & \num{9.037e-07} & 3.85 & \num{1.197e-06} & 3.77 \\
80 & \num{6.212e-08} & 3.93 & \num{8.425e-08} & 3.90 \\
160 & \num{4.069e-09} & 3.97 & \num{5.579e-09} & 3.95 \\
\bottomrule
\end{tabular}
\caption{Example 2, $d=1$: $u(0,t)=u(1,t)=0$, $u(x,0)=1$. Global errors at $t^*=0.1$ and estimated orders of convergence.}
\label{tab:ex2-1d}
\end{table}

\begin{table}[h!]
\centering
\begin{tabular}{rcccc}
\toprule
$m$ & $\|E(t^*)\|_2$ & EOC & $\|E(t^*)\|_\infty$ & EOC \\
\midrule
\multicolumn{5}{c}{\textbf{A: 4th-order central + 4th-order boundary}} \\
\midrule
5 & \num{3.839e-04} & -- & \num{9.144e-04} & -- \\
10 & \num{1.267e-05} & 5.63 & \num{1.725e-05} & 6.55 \\
20 & \num{1.346e-06} & 3.47 & \num{2.675e-06} & 2.88 \\
40 & \num{9.062e-08} & 4.03 & \num{1.904e-07} & 3.95 \\
80 & \num{5.811e-09} & 4.03 & \num{1.236e-08} & 4.02 \\
160 & \num{3.694e-10} & 4.01 & \num{7.876e-10} & 4.01 \\
\midrule
\multicolumn{5}{c}{\textbf{B: 4th-order central + 2nd-order boundary}} \\
\midrule
5 & \num{5.090e-04} & -- & \num{6.740e-04} & -- \\
10 & \num{8.329e-05} & 2.99 & \num{1.285e-04} & 2.73 \\
20 & \num{7.940e-06} & 3.63 & \num{1.411e-05} & 3.42 \\
40 & \num{6.054e-07} & 3.85 & \num{1.135e-06} & 3.77 \\
80 & \num{4.166e-08} & 3.93 & \num{7.994e-08} & 3.90 \\
160 & \num{2.730e-09} & 3.97 & \num{5.294e-09} & 3.95 \\
\bottomrule
\end{tabular}
\caption{Example 2, $d=2$: $u(\cdot,t)_{|\partial\Omega}=0$, $u(x,y,0)=1$. Global errors at $t^*=0.1$ and estimated orders of convergence.}
\label{tab:ex2-2d}
\end{table}

In all four tables, and for both norms, the errors of discretization B decrease
with an EOC that approaches 4. This is the behaviour predicted by Theorems \ref{thm:conv-Euclid} and \ref{thm:conv-max}: although the second derivative is approximated only with second order accuracy at the grid points next to the boundary, the global error is of fourth order. Discretization A also converges with order four, although the sequence of estimated orders is less regular. In Example 2, EOC is very close to $4$ from $m=40$ onwards (see Tables \ref{tab:ex2-1d} and \ref{tab:ex2-2d}). In Example 1 the EOC for $m=160$ is close to $6$. At this point the errors are of the order $10^{-13}$, which is close to the roundoff floor.

Both discretizations show the same order, but not the same error constants.
In Example 2 the errors of discretization B are larger than those of discretization A by a factor of about $7$ on the finest grids, while in Example 1 the difference is considerably larger, about two orders of magnitude for $m=40$ and $m=80$. Hence the simplicity of the second order boundary formula \eqref{secondcentral} is paid for by a larger constant $C$ in the bound $\|E(t)\|\le Ch^4$, which depends on the solution. Since for a fixed accuracy this requires a somewhat finer grid, the benefit of discretization B lies in its easier implementation, which is relevant mainly in higher dimensions.

The results for $d=2$ (Tables \ref{tab:ex1-2d} and \ref{tab:ex2-2d}) are very similar to those for $d=1$ (Tables \ref{tab:ex1-1d} and \ref{tab:ex2-1d}): the errors are of the same order of magnitude and the EOC values are almost
identical. We therefore see no deterioration of the order of convergence when the
dimension increases. The weighted Euclidean norm and the maximum norm give
the same picture, with the maximum norm errors being slightly larger.

We must also observe that in Example 2 the initial function $u_0\equiv 1$ does not match the homogeneous boundary values, so the exact solution is not smooth up to $t=0$ and the smoothness assumption of the theorems is not satisfied at the initial time. Nevertheless, fourth order convergence is observed at $t^*=0.1$ for both discretizations. This suggests that, at positive times, the convergence result is not sensitive to such an incompatibility.

\section{Proof of Theorem~\ref{thm:reduct} -- reduction to homogeneous boundary conditions}
\label{sect:reduction}

The proof of Theorem~\ref{thm:reduct} uses the ideas of the interpolation preservation
as discussed in \cite{GHH-interpol2026}. For notational convenience we first give the proof
for the special case of dimension $d=2$, and then outline the general case.

\subsection{Special case $d=2$}
\label{sect:red2D}

We use the notation $(x,y) \in \Omega = (0,1)\times (0,1)$, and we consider
\begin{equation}\label{eq-diff2D}
 u_t(x,y,t)= \partial_{xx}u(x,y,t) +\partial_{yy}u(x,y,t) + r(x,y,t) , \quad  (x,y) \in \Omega
 \end{equation}
 with Dirichlet boundary condition $u(x,y,t)= \beta (x,y,t)$ for $(x,y)\in \partial \Omega$, and initial condition
 $u(x,y,0)= u_0(x,y)$ for $(x,y)\in \Omega$.
An essential ingredient is the function
 \begin{equation}\label{interpol-2D}
 \begin{array}{rcl}
 \widehat u(x,y,t) &=&   (1-x) \beta (0,y,t) + x \beta (1,y,t)
 + (1-y) \beta (x,0,t) + y \beta (x,1,t) \\[1.2mm]
 &-&  (1-x)(1-y) \beta (0,0,t) - x(1-y) \beta (1,0,t) 
- (1-x)y\beta (0,1,t) - xy\beta (1,1,t) 
 \end {array}
 \end{equation}
 that interpolates the values on the boundary, i.e., $\widehat u(x,y,t)= \beta (x,y,t)$ for
 $(x,y)\in \partial\Omega$.
 We define $\widehat r(x,y, t)$ by
 \begin{equation}\label{eq-diff2D-hat}
 \widehat u_t(x,y,t)= \partial_{xx}\widehat u(x,y,t) +\partial_{yy}\widehat u(x,y,t)+ \widehat 
 r(x,y,t)  \qquad  (x,y) \in \Omega=(0,1)\times (0,1)  .
 \end{equation}
 such that $\widehat u(x,y,t) $ is the solution of \eqref{eq-diff2D-hat}.
 The difference
 \[
 \widetilde u(x,y,t) =u(x,y,t) - \widehat u(x,y,t)
 \]
 is then solution of the differential equation
 \begin{equation}\label{eq-diff2Dtilde}
 \widetilde u_t(x,y,t)= \partial_{xx}\widetilde u(x,y,t) +\partial_{yy}\widetilde u(x,y,t)+ \widetilde r(x,y,t),\quad  
\widetilde r(x,y,t):= r(x,y,t)  - \widehat r(x,y,t),
 \end{equation}
 corresponding to homogeneous boundary conditions $\widetilde u(x,y,t)=0$ for $(x,y)\in \partial\Omega$.
 
 To the differential equations for $u(x,y,t)$, $\widehat u(x,y,t)$, and $ \widetilde u(x,y,t)$ we apply
 space discretization operators like those in Section~\ref{sect:intro} and so obtain the ordinary
 differential equations
 \begin{eqnarray}
 \dot v_{i,j}&=& \partial_{xx}^{(h)}v_{i,j}+\partial_{yy}^{(h)}v_{i,j} + r_{i,j}  ,\qquad  (x_i,y_j) 
 \in \Omega  \label{v-discret}\\[0.5mm]
 \dot {\widehat v}_{i,j}&=& \partial_{xx}^{(h)}\widehat v_{i,j}+\partial_{yy}^{(h)}\widehat v_{i,j} + \widehat r_{i,j}  ,
 \qquad  (x_i,y_j)  \in \Omega  \label{vhat-discret}\\[0.5mm]
 \dot {\widetilde v}_{i,j}&=& \partial_{xx}^{(h)}\widetilde v_{i,j}+\partial_{yy}^{(h)}\widetilde v_{i,j} + \widetilde r_{i,j}  ,
 \qquad  (x_i,y_j)  \in \Omega .  \label{vtilde-discret}
 \end{eqnarray}
 The boundary values are $v_{i,j} (t)= \beta (x_i,y_j,t)$, $\widehat v_{i,j} (t)= \beta (x_i,y_j,t)$, $\widetilde v_{i,j} ( t)= 0$
 for $(x_i,y_j)\in \partial\Omega$,
 and the initial values are
 $v_{i,j} (0)= u_0 (x_i,y_j)$, $\widehat v_{i,j} (0)= \widehat u (x_i,y_j,0)$, $\widetilde v_{i,j} (0)= 
 u_0 (x_i,y_j) - \widehat u (x_i,y_j,0)$  for $(x_i,y_j)\in \Omega$.

Our aim is to bound the error $E_{i,j} = v_{i,j} - u(x_i,y_j,t)$ for the problem with time-dependent Dirichlet
boundary conditions. We split it as
\[
E_{i,j} = \widetilde E_{i,j} + \widehat E_{i,j} ,
\]
where $\widetilde E_{i,j} = \widetilde v_{i,j} - \widetilde u(x_i,y_j,t)$ and $\widehat E_{i,j} = 
\widehat v_{i,j} - \widehat u(x_i,y_j,t)$. The error $\widetilde E_{i,j}$ is that of a problem with
homogeneous Dirichlet boundary conditions, which is $\bigo (h^p)$ by the $3$rd assumption of Theorem~\ref{thm:reduct}.
To complete the proof of Theorem~\ref{thm:reduct} we have to show that $\widehat E_{i,j}$ is
bounded by $\bigo (h^p)$.
\smallskip

{\it Estimation of the error $\widehat E_{i,j}$}.
We note that the error $\widehat E_{i,j}$ only depends on the values
$\beta (x,y,t)$ on the boundary $(x,y)\in \partial\Omega $. 
The interpolated values $\widehat u_{i,j} = \widehat u(x_i,y_j,t)$ at the grid points are given by
\begin{equation*}\label{uhatinerpol}
\begin{array}{rcl}
\widehat u_{i,j}&\!\!=\!\!& (1-x_i) \widehat u_j^{(l)} + x_i \widehat u_j^{(r)}
+  (1-y_j) \widehat u_i^{(d)} + y_j \widehat u_i^{(u)}  \\[1.2mm]
&\!\!-\!\!&   (1-x_i)(1-y_j) \widehat u^{(l,d)}- x_i(1-y_j) \widehat u^{(r,d)}
 - (1-x_i)y_j \widehat u^{(l,u)}-  x_i y_j \widehat u^{(r,u)} .
\end{array}
\end{equation*}
where $\widehat u_j^{(l)} =  \beta (0,y_j,t)$, $\widehat u_j^{(r)} =  \beta (1,y_j,t)$,
$\widehat u_i^{(d)} =  \beta (x_i,0,t)$, $\widehat u_i^{(u)} =  \beta (x_i,1,t)$, and
$\widehat u^{(l,d)} = \beta (0,0,t)$, $\widehat u^{(r,d)} = \beta (1,0,t)$, 
$\widehat u^{(l,u)} = \beta (0,1,t)$, $\widehat u^{(r,u)} = \beta (1,1,t)$. 
The letters $l,r,d,u $ stand for left, right, down, and up. We use a similar notation also for $\widehat r_{i,j}$.
Inserting this ansatz into the differential equation \eqref{eq-diff2D-hat} for $\widehat u (x,y,t)$,
a comparison of coefficients leads to
\begin{equation}\label{coeff-uhat}
\begin{array}{l}
\dot {\widehat u}_{j}^{(l)}= \partial_{yy}{\widehat u}_{j}^{(l)} + \widehat r_j^{(l)},\qquad
\dot {\widehat u}_{j}^{(r)}= \partial_{yy}{\widehat u}_{j}^{(r)} + \widehat r_j^{(r)},\qquad
\dot {\widehat u}_{i}^{(d)}= \partial_{xx}{\widehat u}_{i}^{(d)} + \widehat r_i^{(d)},\qquad
\dot {\widehat u}_{i}^{(u)}= \partial_{xx}{\widehat u}_{i}^{(u)} + \widehat r_i^{(u)} , \\[1.2mm]
\dot {\widehat u}^{(l,d)}=  \widehat r^{(l,d)},\qquad
\dot {\widehat u}^{(r,d)}=  \widehat r^{(r,d)},\qquad
\dot {\widehat u}^{(l,u)}=  \widehat r^{(l,u)},\qquad
\dot {\widehat u}^{(r,u)}=  \widehat r^{(r,u)}.
\end{array}
\end{equation}
The main observation is that also the solution of the discretization \eqref{vhat-discret}
can be written as
\begin{equation}\label{vhatinerpol}
\begin{array}{rcl}
\widehat v_{i,j}&\!\!=\!\!& (1-x_i) \widehat v_j^{(l)} + x_i\widehat v_j^{(r)}
+  (1-y_j) \widehat v_i^{(d)} + y_j \widehat v_i^{(u)} \\[1.2mm]
&\!\!-\!\!&  (1-x_i)(1-y_j) \widehat v^{(l,d)}- x_i(1-y_j) \widehat v^{(r,d)}
 - (1-x_i)y_j\widehat v^{(l,u)}- x_iy_j \widehat v^{(r,u)} .
\end{array}
\end{equation}
This is seen as follows: for any space discretization that is at least second order accurate
(i.e., $\partial_{xx}^{(h)} (a+b x_i) = 0$
for all $a$ and $b$) we have $ \partial_{xx}^{(h)} \widehat v_{i,j}=  (1-y_j)  \partial_{xx}^{(h)} \widehat v_i^{(d)}
 + y_j  \partial_{xx}^{(h)} \widehat v_i^{(u)} $ and $\partial_{yy}^{(h)} \widehat v_{i,j}= (1-x_i)  \partial_{yy}^{(h)} \widehat v_j^{(l)} + x_i  \partial_{yy}^{(h)} \widehat v_j^{(r)}$.
 Inserting the ansatz \eqref{vhatinerpol} into \eqref{vhat-discret} shows that \eqref{vhatinerpol} is the solution if,
 by a comparison of coefficients,
\begin{equation}\label{coeff-vhat}
\begin{array}{l}
\dot {\widehat v}_{j}^{(l)}= \partial_{yy}^{(h)}{\widehat v}_{j}^{(l)} + \widehat r_j^{(l)},\qquad\!
\dot {\widehat v}_{j}^{(r)}= \partial_{yy}^{(h)}{\widehat v}_{j}^{(r)} + \widehat r_j^{(r)},\qquad\!
\dot {\widehat v}_{i}^{(d)}= \partial_{xx}^{(h)}{\widehat v}_{i}^{(d)} + \widehat r_i^{(d)},\qquad\!
\dot {\widehat v}_{i}^{(u)}= \partial_{xx}^{(h)}{\widehat v}_{i}^{(u)} + \widehat r_i^{(u)} ,\!\! \\[1.2mm]
\dot {\widehat v}^{(l,d)}=  \widehat r^{(l,d)},\qquad
\dot {\widehat v}^{(r,d)}=  \widehat r^{(r,d)},\qquad
\dot {\widehat v}^{(l,u)}=  \widehat r^{(l,u)},\qquad
\dot {\widehat v}^{(r,u)}=  \widehat r^{(r,u)},
\end{array}
\end{equation}
with the same initial conditions as for $\widehat u$.
Consequently, the error $\widehat E_{i,j} = \widehat v_{i,j}(t)-\widehat u (x_i,y_j,t)$ is given by
\begin{equation}\label{ehatinterpol}
\begin{array}{rcl}
\widehat E_{i,j} &\!\!=\!\!&  (1-x_i) \widehat E_j^{(l)} + x_i \widehat E_j^{(r)}
+  (1-y_j) \widehat E_i^{(d)} + y_j \widehat E_i^{(u)} \\[1.2mm]
&\!\!-\!\!& (1-x_i)(1-y_j) \widehat E^{(l,d)}- x_i(1-y_j) \widehat E^{(r,d)}
 - (1-x_i)y_j \widehat E^{(l,u)} - x_iy_j \widehat E^{(r,u)},
\end{array}
\end{equation}
whose coefficients are the difference of those for $\widehat u_{i,j}$ and $\widehat v_{i,j}$.
 The time derivative of $\widehat E^{(l,d)}$ is zero.
 Since $\widehat E^{(l,d)} (0) = 0$, this function vanishes identically. The same is true
 for $\widehat E^{(r,d)}$, $\widehat E^{(l,u)}$, and $\widehat E^{(r,u)}$.
 Consequently, the second line in the equation for $\widehat E_{i,j}$ is not present.
 It remains to bound the expressions $\widehat E_j^{(l)}$, $\widehat E_j^{(r)}$, $\widehat E_i^{(d)}$, 
 and $\widehat E_i^{(u)}$. The important fact is that the differential equation \eqref{coeff-vhat} for
 $\widehat v_j^{(l)}$ is the space discretization of the 1D diffusion
 equation \eqref{coeff-uhat} for $\widehat u_j^{(l)}$, which has time-dependent boundary conditions.
 By the second assumption of Theorem~\ref{thm:reduct} the error $\widehat E_j^{(l)}$ is of size
 $\bigo(h^p)$. The same is true for $\widehat E_j^{(r)}$, $\widehat E_i^{(d)}$, 
 and $\widehat E_i^{(u)}$. By \eqref{ehatinterpol} this implies that also $\widehat E_{i,j} $ is of
 size $\bigo (h^p)$. Since $\widetilde E_{i,j}$ is bounded by $\bigo (h^p)$ by the third assumption of
 Theorem~\ref{thm:reduct}, the statement follows from $E_{i,j} = \widetilde E_{i,j} + \widehat E_{i,j} $.

\subsection{General case}
\label{sect:redgen}

The previous proof for dimension $d=2$ extends straightforwardly to arbitrary space dimension.
Let us just mention some steps.
We consider the diffusion equation \eqref{eq-diff1D} with time-dependent boundary conditions
$\beta (\vec x ,t)$ and solution $u(\vec x ,t)$. We have to extend the interpolation \eqref{interpol-2D} to arbitrary dimension.
For $k=1,\dots,d$, we define the 1D linear interpolation operator $P_k$ acting on a function $v(\vec x)$:
\[
(P_k v )(\vec x) =(1-x_k) v (x_1, \dots, x_{k-1}, 0, x_{k+1}, \dots, x_d) + 
x_k v (x_1, \dots, x_{k-1}, 1, x_{k+1}, \dots, x_d).
\]
The multidimensional boundary interpolant $\widehat u (\vec x,t)$ is constructed using the Boolean sum of these operators evaluated on the boundary data $\beta$:
\begin{equation}\label{boolean}
\widehat u(\vec x ,t) = \biggl(\, \bigoplus_{k=1}^d P_k \biggr) \beta(\vec{x},t) = \biggl( I - \prod_{k=1}^d \bigl(I - P_k\bigr) \biggr) \beta(\vec{x},t).
\end{equation}
By construction, $\widehat u (\vec x,t )= \beta (\vec x ,t)$ on $\partial \Omega$. We define the inhomogeneity
$\widehat r(\vec{x}, t)$ such that $\widehat u (\vec x,t)$ exactly satisfies the differential equation
(c.f., formula \eqref{eq-diff2D-hat}).
The difference $\widetilde u(\vec{x},t) = u(\vec{x},t) - \widehat u(\vec{x},t)$ then satisfies the homogeneous
Dirichlet problem, for which the space discretization introduces an error of size $\bigo (h^p)$ by the
$3$rd assumption of Theorem~\ref{thm:reduct}.

To bound the error, introduced by the space discretization of the differential equation for $\widehat u(\vec x ,t)$,
we expand the product in \eqref{boolean} into terms that correspond to corners ($P_1 \cdots  P_d$),
to edges (product of $d-1$ interpolation operators), and to faces of dimensions $2$ to $d-1$. As in the $2$-dimensional
case the errors can be seen as the error of a diffusion problem in dimension $\le d-1$, so that the
$2$nd assumption of Theorem~\ref{thm:reduct} applies. This completes the proof for the general $d$-dimensional
case.

\section{Proof of Theorem~\ref{thm:conv-Euclid} (convergence in Euclidean norm)}
\label{sect:conv-Euclid}

We consider the discretized
linear problem \eqref{eq-diff1Dnum}, where $\partial_{x_kx_k} ^{(h)}$ is defined by
the central difference approximations \eqref{fourthcentral} and
\eqref{secondcentral}.
Notice that by Theorem~\ref{thm:reduct} we can assume without loss of generality that the Dirichlet
boundary conditions are homogeneous.

In dimension $d\ge 2$ it is convenient to use tensor notation.
With
\[
v(t) = \big\{ v_{(j_1,\ldots , j_d)} (t)\,\big| ~  j_k = 1,\ldots , m_k,~k=1,\ldots d \big\},\quad
r(t) = \big\{ r_{(j_1,\ldots , j_d)} (t)\,\big| ~  j_k = 1,\ldots , m_k,~k=1,\ldots d \big\}
\]
the linear system \eqref{eq-diff1Dnum} can be written as
\begin{equation}\label{ODE-system}
\dot v(t) = D\, v(t) + r(t) .
\end{equation}
The matrix $D$ is a Kronecker sum (see \cite{HornJohnson91}), 
given by
\begin{equation}\label{DDD}
D=D^{(1)}+\ldots + D^{(d)},\qquad D^{(k)} = I_1\otimes\dots\otimes I_{k-1} \otimes D_{x_k , x_k}\otimes
I_{k+1}\otimes\dots\otimes I_d ,
\end{equation}
where $I_l$ is the identity matrix of dimension $m_l$,
and $D_{x_kx_k}$ is of dimension $m_k$.
Omitting the subscript $k$ in $x_k$, $m_k$,
and $h_k=1/(m_k+1)$, it is given by the
centrosymmetric $m$-dimensional matrix
\begin{equation}\label{Dxx-matrix} 
D_{xx} = \frac 1 {h^2} \widehat D_{xx}, \qquad
\widehat D_{xx}= \frac 1{12}\left( \begin{array}{rrrrrrrrrr} -24& 12 & 0 & 0 &  & & & & & 0 \\[0.1pc] 16 & -30 & 16 & -1 & 0 & & & & & 0\\[0.1pc]  
-1& 16 & -30 & 16  & -1  & 0 & & & & 0\\[0.1pc] 
0&  -1&16 & -30 & 16  & -1  & 0 & & & 0\\[0.1pc]
\vdots & &  \ddots & \ddots  & \ddots  & \ddots   & \ddots  &  &  & \vdots 
\end{array}\right) .
 \end{equation}
The local truncation error of the space discretisation is defined by
\begin{equation}\label{local-error}
\sigma_h(t):=\dot u(t)-\bigl(D u(t) + r(t)\bigr), 
\end{equation}
where $u(t) = \big\{ u_{(j_1,\ldots , j_d)} (t)\,\big| ~  j_k = 1,\ldots , m_k,~k=1,\ldots d \big\}$ with
$u_{(j_1,\ldots , j_d)} (t) = u(x_{j_1}^{(1)}, \ldots , x_{j_d}^{(d)},t)$ is the restriction
of the exact solution of \eqref{eq-diff1D} to the grid.
Under adequate regularity assumptions  on the exact solution, by using Taylor expansions, we have that
\begin{equation}\label{eq2-51}
\sigma_h(t)= \sigma_h^{(1)} (t) + \ldots + \sigma_h^{(d)} (t) ,
\end{equation} 
where the $(j_1,\ldots , j_d)$th component of $\sigma_h^{(k)}(t)$ is given by
\begin{equation}\label{eq2-52}
\sigma_{h,(j_1,\ldots ,j_d)}^{(k)}(t)= -\frac {h_k^2 }{12} \Big(\partial^{4}_{x_k} u(x_{j_1}^{(1)}, \ldots , x_{j_d}^{(d)},t) \, \delta_{1,j_k} \, +~
\partial^{4}_{x_k} u(x_{j_1}^{(1)}, \ldots , x_{j_d}^{(d)},t) \, \delta_{m_k,j_k}\Bigr) + \,\bigo (h_k^4) .
\end{equation} 
Here, $\delta_{i,j}$ is the Kronecker delta function.

\subsection{Core of the proof}
\label{sect:core-thm1}

Our aim is to prove that the space discretization \eqref{fourthcentral}-\eqref{secondcentral}
gives a $4$th order approximation in spite of the fact that $\partial_{x_kx_k} u$
is only approximated by a second order discretization at the end points.
In view of extending Theorem 5.2 of \cite[p.\,85]{HV-2003} we shall need the following properties
(the proofs of Lemma~\ref{lem:xi} and Lemma~\ref{lem:lognorm} will be given in
subsections \ref{sect:locerror} and \ref{sect:loganorm} below).

\begin{lemma}\label{lem:xi}
Consider the discretization \eqref{fourthcentral}-\eqref{secondcentral} applied to the problem
\eqref{eq-diff1D} with homogeneous boundary conditions.
The component $\sigma_h^{(k)} (t)$ of the
local truncation error \eqref{eq2-51} can then be expressed as
\begin{equation}\label{loc-err-h2}
\sigma_h^{(k)}(t)= h_k^4\Big(D^{(k)}\,\xi^{(k)}(t) + \eta^{(k)}(t)\Big),\end{equation} 
where $\xi^{(k)} (t)$, $\dot \xi^{(k)}(t)$ and $\eta^{(k)} (t)$ are bounded in the weighted Euclidean and maximum norms.
We further have
that $D^{(l)} \,\xi^{(k)}(t) $ is bounded for $l\ne k$.
\end{lemma}

The stability of the differential equation \eqref{ODE-system} is obtained by the following result.

\begin{lemma}\label{lem:lognorm}
The Euclidean logarithmic norm of the matrix $D_{xx}$ of \eqref{Dxx-matrix} is negative and bounded by
\begin{equation}\label{log-norm}
\mu_2 (D_{xx}) \le  \mu = - \pi^2 \Bigl( 1 - \frac {4(2-a)}{(a-1)}\, h + \bigo (h^2) \Bigr)  ,
\end{equation} 
where $a =2-\gamma/12$ with $\gamma =5/4$. A computable upper bound is given in formula
\eqref{computable} below.
\end{lemma}

As a consequence of \eqref{ODE-system} and \eqref{local-error} and of Lemma~\ref{lem:xi},
the global error
$E(t)=v(t)-u(t)$ satisfies
\[
\dot E(t) = D\, E(t) - \sigma_h(t)  = D\, E(t) -  \sum_{k=1}^d h_k^4\Big(D^{(k)}\, \xi^{(k)}(t) +  \eta^{(k)}(t)\Big) .
\]
Putting 
\begin{equation}\label{Ezero}
E_0(t) =E(t) - \sum_{k=1}^d h_k^4 \,\xi^{(k)}(t) ,
\end{equation}
differentiation with respect to $t$ yields
\[
\dot E_0 (t) = D E  (t)  - \sum_{k=1}^d h_k^4\Bigl( \dot \xi^{(k)} (t) + D^{(k)}\, \xi^{(k)}(t) 
+  \eta^{(k)}(t)\Big) 
= D E_0(t) - \sum_{k=1}^d h_k^4 \Bigl( \dot \xi^{(k)} (t)  + \eta^{(k)} (t) - \sum_{l\ne k} D^{(l)} \xi^{(k)} \Bigr) ,
\]
where we have used $D=D^{(1)} + \ldots + D^{(d)}$. By Theorem~\ref{thm:reduct} we can assume that
the Dirichlet boundary conditions are homogeneous. Consequently, by Lemma~\ref{lem:xi}, the inhomogeneity
of the differential equation for $E_0(t)$ is bounded of size $\bigo (h^4)$.

Since the logarithmic norm of a Kronecker sum equals the sum of the individual logarithmic norms, it
follows from Lemma~\ref{lem:lognorm}
that $\mu_2(D) = \mu_2 \bigl(D^{(1)} + \ldots + D^{(d)}\bigr) \le d \mu < 0$. Standard estimates imply that
$E_0(t)$ is $\bigo (h^4)$. By definition of $E_0(t)$ this also implies that $E(t)$ is bounded of size
$\bigo (h^4)$. The proof of Theorem~\ref{thm:conv-Euclid} is thus complete.

\subsection{Local error -- proof of Lemma~\ref{lem:xi}}
\label{sect:locerror}

We shall construct vectors $\upxi^{(1)}$ and $\upxi^{(m)}$ that are bounded
independent of the dimension $m$ and satisfy
\begin{equation}\label{order2-4}
 \widehat D_{xx} \, \upxi^{(1)} = \vec{e}_{1}, \qquad  \widehat D_{xx} \, \upxi^{(m)} = \vec{e}_{m} ,
\end{equation}
where $\vec e_1 = (1,0,\ldots ,0)^\top$ and $\vec e_m = (0,\ldots ,0,1)^\top$ are $m$-dimensional
unit vectors.
This implies that  $h^2  \vec{e}_{1} = h^2  \widehat D_{xx} \, \upxi^{(1)}  = h^4   D_{xx} \, \upxi^{(1)} $
and an analogous relation with $1$ replaced by $m$.

The $\bigo (h_k^4)$-term in \eqref{eq2-52} gives rise to $h_k^4 \eta^{(k)} (t)$ in \eqref{loc-err-h2}, and shows that
$\eta^{(k)}(t)$ is bounded.
Because of $h_k^2 \vec e_1 = h_k^4 D_{x_k , x_k}  \upxi^{(1)}$ (and the analogous relation with $1$ replaced by $m_k$),
we see that the dominant term in \eqref{eq2-52} is $h_k^4 D^{(k)} \xi^{(k)} (t)$ with
\begin{equation}\label{xi-jj-k}
\xi _{(j_1,\ldots , j_d)}^{(k)} (t) = 
-\frac {1 }{12} \Big(\partial^{4}_{x_k} u(x_{j_1}^{(1)}, \ldots , x_1^{(k)}, \ldots ,x_{j_d}^{(d)},t) \,  \upxi_{j_k}^{(1)} \, +~
\partial^{4}_{x_k} u(x_{j_1}^{(1)}, \ldots , x_{m_k}^{(k)}, \ldots , x_{j_d}^{(d)},t) \,   \upxi_{j_k}^{(m_k)}\Bigr) .
\end{equation}
The argument of the fourth derivative is $\bigl( x_{j_1}^{(1)}, \ldots , x_{ j_d}^{(d)}\bigr)$ with exception of the
$k$th position. This completes the proof of Lemma~\ref{lem:xi}.

We still have to find vectors $ \upxi^{(1)}$ and $\upxi^{(m)}$ such that \eqref{order2-4} holds.
For this we let $\upxi^{(1)} = (\xi_1,\ldots , \xi_m )^\top$. The first linear equation \eqref{order2-4} then reads
\begin{equation}\label{recurrence}
- \xi_{j-2} + 16\, \xi_{j-1} - 30\, \xi_j + 16\, \xi_{j+1} - \xi_{j+2} = 0\qquad\hbox{for}\quad j=2, \ldots , m-1
\end{equation}
together with
\begin{equation}\label{recurrence2}
\xi_0 = 0, \qquad \xi_{m+1} =0,\qquad  \xi_0 - 2\, \xi_1 + \xi_2 = 1, \qquad \xi_{m-1} - 2\, \xi_m + \xi_{m+1} = 0 .
\end{equation}
The characteristic equation of the recurrence relation \eqref{recurrence} is
\[
0 = \rho^4 - 16\,\rho^3 + 30\,\rho^2 - 16\, \rho + 1 = (\rho -1 )^2 (\rho^2 - 14 \,\rho +1 ),
\]
and has a double root at $\rho=1$ and single roots at $\rho_0 = 7-4\sqrt 3\approx 0.0718$ and $\rho_0^{-1} = 7+ 4\sqrt 3$.
The general solution of \eqref{recurrence} is
\[
\xi_j = a + b\, j + c\,\rho_0^j + d \,\rho_0^{-j} .
\]
The coefficients $a,b,c,d$ have to be determined by the relations \eqref{recurrence2}.
The last relation of \eqref{recurrence2}, which does not depend on the parameters $a$ and $b$, yields
\[
c\, \rho_0^m \bigl( \rho_0^{-1} - 2 + \rho_0 \bigr) + d\, \rho_0^{-m} \bigl( \rho_0 - 2 + \rho_0^{-1} \bigr) = 0\qquad \hbox{and}\qquad
d = - c\, \rho_0^{2m} .
\]
Using this relation, the third condition of  \eqref{recurrence2}, which again is independent of $a$ and $b$, gives
\[
c\, \bigl( 1 - 2 \,\rho_0+ \rho_0^2 \bigr) + d\, \rho_0^{-2} \bigl( 1 - 2 \,\rho_0+ \rho_0^2 \bigr) = 1 \qquad \hbox{and}\qquad
c = \frac{1}{(1-\rho_0)^2 (1-\rho_0^{2m-2} )} .
\]
The first two conditions of \eqref{recurrence2} become
\[
a+c+d =0, \qquad a+ b\,(m+1) + c\, \rho_0^{m+1} + d\, \rho_0^{-m-1} = 0 ,
\]
which lead to
\[
a = - \frac{(1-\rho_0^{2m})}{(1-\rho_0)^2 (1-\rho_0^{2m-2} )} ,\qquad b =  h \, \frac{ (1-\rho_0^{m+1})}
{(1-\rho_0)^2 (1-\rho_0^{m-1} )} .
\]
Neglecting the exponentially small term $\rho_0^{2m}$, we get
\[
\upxi^{(1)} = \frac {1} {(1-\rho_0)^2} \Bigl( -1+x_j + \rho_0^j\Bigr)_{j=1}^m , \qquad
\upxi^{(m)} = \frac {1} {(1-\rho_0)^2} \Bigl( - x_j  + \rho_0^{m+1-j} \Bigr) _{j=1}^m .
\]
The second equation is obtained by symmetry. The vectors $ \upxi^{(1)}$ and $ \upxi^{(m)}$ are seen to be bounded
in the weighted Euclidean and maximum norms independent of
the dimension $m$. This proves the boundedness of $\xi^{(k)}(t)$ and $\dot \xi^{(k)}(t)$.

Assume homogeneous Dirichlet boundary conditions and consider the $(d-1)$-dimensional face of $\Omega$
that is orthogonal to the $l$-axis. On this face, not only the solution $u(\vec x )$ vanishes, but also all derivatives
with respect to variables $x_k$ with $k\ne l$. This proves that the expression $\xi^{(k)}(t)$
from \eqref{xi-jj-k} vanishes, if $x_{j_l}^{(l)}$ is replaced by $0$ or by $1$. Consequently,
the expression $\xi^{(k)}(t)$ considered as a function of the $l$th variable vanishes
at the border so that $D^{(l)} \xi^{(k)}(t)$ is bounded for $l\ne k$.
This completes the proof of Lemma~\ref{lem:xi}.

\subsection{Logarithmic norm -- proof of Lemma~\ref{lem:lognorm}}
\label{sect:loganorm}

The logarithmic norm of $D_{xx} = h^{-2} \widehat D_{xx}$ from  \eqref{Dxx-matrix} is the smallest number
$ h^{-2}\mu$ such that
\[
q (\vec u ) \le \mu\, \| \vec u \|_2^2, \qquad  q(\vec u ) = \vec u^\top \widehat D_{xx}\vec u 
\]
for all vectors $\vec u = (u_1,\ldots ,u_m)^\top$. In the following it is convenient to work with the vector $\vec v$
given by
\[
v_0=u_1,\quad v_m = -u_{m}, \quad v_j = u_{j+1}- u_j, \quad j=1,\ldots , m-1 .
\]
A straight-forward computation shows that in terms of $\vec v$ the quadratic form $q(\vec u )$ becomes
\begin{equation}\label{quadr}
q(\vec u ) = - \sum_{j=3}^{m-3} v_j^2 - \frac 1 {12}\sum_{j=3}^{m-2} (v_j - v_{j-1} )^2 +
 (v_0,v_1,v_2 ) \, M \! \begin{pmatrix} v_0\\ v_1 \\v_2 \end{pmatrix} +
  (v_m,v_{m-1},v_{m-2} ) \, M \! \begin{pmatrix} v_m\\ v_{m-1} \\v_{m-2} \end{pmatrix} , 
\end{equation}
where the $3$-dimensional matrix $M$ is given by
\begin{equation}\label{matrixM}
 M =  \frac 1{12} \begin{pmatrix} -11&\! -1/2& 1/2 \\ -1/2 & -14 &1 \\ ~~1/2 & ~1& -13 \end{pmatrix}, \qquad
 M_\gamma =  \frac 1{12} \begin{pmatrix} -11-\gamma&\! -1/2& 1/2 \\ -1/2 & -14 &1 \\ ~~1/2 & ~1& -13 \end{pmatrix} .
 \end{equation}
 A computation of the eigenvalues shows that the logarithmic norm of $M$ is approximately $-0.905$. To get the same coefficient in the estimate of the first and the last two terms in \eqref{quadr}, we modify
 the element $m_{11}$ in such a way that the matrix $M_\gamma$ has an eigenvalue equal to $-1$.
 This can be done by computing $\gamma$ such that $\det (M_\gamma +I)=0$. This gives
 $\gamma = 5/4$. It turns out that the matrix $M_{5/4}$  has logarithmic norm $-1$.
 The identity \eqref{quadr} can be written as (for $m=5$ below we adopt the convention that empty sums are zero)
 \[
q(\vec u ) =\frac{\gamma}{12} v_0^2 - \sum_{j=3}^{m-3} v_j^2 + \frac{\gamma}{12} v_m^2
- \frac 1 {12}\sum_{j=3}^{m-2} (v_j - v_{j-1} )^2 +
 (v_0,v_1,v_2 ) \, M_\gamma \! \begin{pmatrix} v_0\\ v_1 \\v_2 \end{pmatrix} +
  (v_m,v_{m-1},v_{m-2} ) \, M_\gamma \! \begin{pmatrix} v_m\\ v_{m-1} \\v_{m-2} \end{pmatrix} \! .
\]
With $\gamma = 5/4$ and $\mu (M_\gamma )=-1$  we can now bound
 \[
q(\vec u ) \le \Bigl( -1 +\frac{\gamma}{12}\Bigr) v_0^2 - \sum_{j=1}^{m-1} v_j^2 + \ \Bigl( -1 +\frac{\gamma}{12}\Bigr) v_m^2
= \Bigl( -1 +\frac{\gamma}{12}\Bigr) u_1^2 - \sum_{j=1}^{m-1} (u_{j+1} - u_j)^2 + \ \Bigl( -1 +\frac{\gamma}{12}\Bigr) u_m^2 .
\]
This proves that
\[
q(\vec u ) \le \vec u^\top T_a \,\vec u , \qquad
T_a
= \left( \begin{array}{ccccc} 
-a & 1 & 0  & \cdots  & 0 \\[-2mm] 
1 & -2 & 1 & \ddots & \vdots  \\[-1.2mm]  
0& \ddots & \ddots & \ddots  &  0 \\[-1.9mm] 
\vdots & \ddots &1 & -2   & 1 \\[0.2mm]
0 & \cdots & 0 & 1   & - a 
\end{array}\right) , \qquad a = 2 - \frac\gamma {12} ,
\]
where $T_a$ is a tridiagonal matrix. The problem is thus reduced to the computation of the logarithmic norm
of a tridiagonal matrix, for which we compute the eigenvalues of $T_a$.

Let $\lambda$ be an eigenvalue and $v=(v_1,\ldots , v_m)^\top$ the corresponding eigenvector of $T_a$, then we have 
the recursion
\begin{equation}\label{recursion}
v_{j-1} - (2+\lambda ) v_j + v_{j+1} = 0
\end{equation}
for $j=2,\ldots ,m-1$, and
\begin{equation}\label{rec0m}
-(a + \lambda ) v_1 + v_2 = 0,\qquad v_{m-1}  - (a + \lambda ) v_m = 0.
\end{equation}
We introduce the values $v_0$ and $v_{m+1}$ such that the recursion
\eqref{recursion} is valid also for $j=1$ and $j=m$. The condition \eqref{rec0m} can then be
written as 
\begin{equation}\label{rec0mn}
v_0 - (2-a ) v_1 = 0, \qquad v_{m+1} - (2-a ) v_m = 0 .
\end{equation}
The solution of the $3$-term recurrence relation \eqref{recursion}
is $v_j = c \alpha_1^j + d \alpha_2^j$ (for $j=0,1,\ldots , m+1$), where $\alpha_1, \alpha_2$ are
the solution of $\alpha^2 - (2+\lambda )\alpha +1 =0 $ and thus satisfy
\begin{equation}\label{alpha12}
\alpha_1 + \alpha_2 = 2 + \lambda, \qquad \alpha_1 \alpha_2 = 1 .
\end{equation}
Note that since $-4<\lambda <0$ the values $\alpha_1$ and $\alpha_2$ are complex conjugate.
Inserting $v_j$ into \eqref{rec0mn} yields
\[
c+d = (2-a ) (c\,\alpha_1 + d\,\alpha_1^{-1}), \qquad 
c\,\alpha_1^{m+1}+d\, \alpha_1^{-m-1}= (2-a ) (c\,\alpha_1^m + d\,\alpha_1^{-m}) .
\]
This linear system for $c,d$ has a non-trivial solution iff
\begin{equation}\label{alpha1}
\alpha_1^{-m-1} \bigl( 1 -(2-a )\alpha_1 \bigr)^2 = \alpha_1^{m+1} \bigl( 1 -(2-a )\alpha_1^{-1} \bigr)^2 \qquad\hbox{or}\qquad
\alpha_1^{m+1} = \pm\, \frac{1 -(2-a )\alpha_1 }{1 -(2-a )\alpha_1^{-1} } .
\end{equation}
Since $\alpha_1$ and the right-hand side of \eqref{alpha1} are of modulus $1$, we can write
\begin{equation}\label{phipsi}
\alpha_1 = \e^{\iu \varphi} , \qquad 
\frac{1 -(2-a )\e^{\iu \varphi} }{1 -(2-a )\e^{-\iu \varphi} }  = \e^{\iu \psi(\varphi )} ,
\end{equation}
so that the condition \eqref{alpha1} becomes
\begin{equation}\label{alpha1n}
(m+1)\varphi = \psi (\varphi ) + k \pi,\qquad k=1,\ldots , m .
\end{equation}
The function $\psi (\varphi )$ satisfies $\psi (0)=0$, $\psi (-\varphi ) = - \psi (\varphi )$, and can be computed from
\eqref{phipsi} to give
\[
\psi (\varphi ) = - \arctan \biggl( \frac {2\bigl( 1- (2-a ) \cos \varphi \bigr) (2-a ) \sin \varphi }
{\bigl( 1- (2-a ) \cos \varphi \bigr)^2 - \bigl( (2-a ) \sin \varphi \bigr)^2} \biggr)  =
-2 \arctan \biggl( \frac {(2-a) \sin \varphi}{1- (2-a) \cos \varphi } \biggr) .
\]
The second identity follows from the doubling theorem for the inverse tangent function, because
the modulus of the argument of $\arctan$ to the right is smaller than $1$.
Note that $\psi (\varphi ) \equiv 0$ for $a = 2$. The solution $\varphi$ of \eqref{alpha1n} with $k=1$ together with the
definition $\alpha_1 = \e^{\iu\varphi}$ and~\eqref{alpha12} yields the logarithmic norm of $T_a$.

For small values of $\varphi$ we get by Taylor series expansion
\[
\psi (\varphi ) = -\, \frac {2(2-a)}{a -1} \, \varphi + \bigo (\varphi^3 )  .
\]
The value $\varphi$ obtained from \eqref{alpha1n} for $k=1$ is given by (note that $h=1/(m+1)$)
\begin{equation}\label{varphif}
\Bigl( 1 + \frac {2(2-a)}{a -1}\, h \Bigr) \, \varphi = h\,\pi + \bigo (h \varphi^3) .
\end {equation}
Using \eqref{alpha12} the logarithmic norm of $T_a$ is then given by
\[
\mu_2 (T_a) = -\,2 (1 - \cos \varphi ) = - \,4 \sin^2 (\varphi /2 ) = -\,\varphi^2 + \bigo (\varphi^4) =
-\, h^2\pi^2 \Bigl( 1 - \frac {4(2-a)}{(a-1)}\, h + \bigo (h^2) \Bigr) .
\]
As a consequence we have, with $a =2-\gamma/12$ and $\gamma =5/4$,
\[
\mu_2(D_{xx} )= h^{-2} \mu_2 ( \widehat D_{xx} ) \le h^{-2} \mu_2(T_a) \le 
- \pi^2 \Bigl( 1 - \frac {4(2-a)}{(a-1)}\, h + \bigo (h^2) \Bigr) .
\]
To get a computable upper bound we use the fact that $\psi (\varphi )$ is convex on the interval $[0,\pi ]$.
This follows  by a straight-forward computation from (with $b=2-a = \gamma /12 =  5/48$)
\[
\psi ' (\varphi ) = - \frac {2b (\cos \varphi -b)}{1- 2b \cos \varphi + b^2}, \qquad
\psi '' (\varphi ) = \frac {2b (1-b^2) \sin \varphi }{(1- 2b \cos \varphi + b^2)^2}  > 0 .
\]
The exact solution of \eqref{alpha1n} with $k=1$  is therefore larger than the intersection $\varphi^*$ of 
the line $(m+1)\varphi - \pi$ with the tangent of $\psi ( \varphi )$ at $0$. This intersection point is given by
\eqref{varphif} with the $\bigo (h\varphi^3)$ term removed.
A computable upper bound is therefore 
\begin{equation}\label{computable}
\mu_2(D_{xx} )  \le \frac 1{h^2}\, \mu_2(T_a) \le  - \frac 4{h^2} \,\sin ^2 \Bigl( \frac {\varphi^*} 2\Bigr), \qquad
\Bigl( 1 + \frac {2(2-a)}{a -1}\, h \Bigr) \, \varphi^* = h\,\pi .
\end{equation}

\section{Proof of Theorem~\ref{thm:conv-max} (convergence in maximum norm)}
\label{sect:conv-max}

By Theorem~\ref{thm:reduct} it is sufficient to consider homogeneous Dirichlet boundary conditions.
The proof uses the same ideas as for the Euclidean case
(Section~\ref{sect:conv-Euclid}). However, since the logarithmic norm of the matrix
$D$ of \eqref{DDD} is not negative in the maximum norm,
we prove that the semigroup $\e^{tD}$ is bounded independently of $t\ge 0$ and of the space discretization.
We give a resolvent bound for the matrix $D_{xx}$ in Section~\ref{sect:resolvent}. In Section~\ref{sect:semigroup}
we prove the semigroup bound by reducing it to space dimension $1$.

\subsection{Convergence proof in arbitrary space dimension}
\label{sect:connvergence}

As in Section~\ref{sect:core-thm1} for the Euclidean norm, we consider the
global error $E(t)=v(t)-u(t)$, where $v(t)$ is the solution of the discretized problem \eqref{ODE-system},
and $u(t)$ is the restriction of the solution of \eqref{eq-diff1D} to the grid.
We use the fact that the components of the local error are given
by Lemma~\ref{lem:xi}, and we consider the shifted error
\begin{equation}\label{shift-error}
E_0(t) = E(t) - \sum_{k=1}^d h_k^4 \,\xi^{(k)}(t) ,
\end{equation}
which, as explained in Section~\ref{sect:core-thm1}, is solution of the differential equation
\begin{equation}\label{diffeq-E0}
\dot E_0(t) = D E_0(t) - \sum_{k=1}^d h_k^4 \,\zeta^{(k)} (t) 
\end{equation}
with functions $\zeta^{(k)} (t)$ bounded in the maximum norm.
Instead of bounding the solution of \eqref{diffeq-E0} by using the negative logarithmic norm,
which is not possible for the maximum norm, we
apply the variation of constants formula,
\begin{equation*}
E_0(t)  = \e^{tD}E_0 (0)- \sum_{k=1}^d h_k^4 \int_0^t \e^{(t-s)D} \zeta^{(k)} (s)\, \d s.
\end{equation*}
At this point we assume that
\begin{equation}\label{semigroup-bound}
\|\e^{tD}\|_{\infty} \le C_S \quad \hbox{for ~~}  t \ge 0,
\end{equation}
where $C_S \ge 1$ is a constant independent of the grid spacings, and $\|\cdot\|_\infty$
denotes the induced matrix maximum norm.
This assumption will be justified in Sections~\ref{sect:resolvent} and \ref{sect:semigroup} below.

Taking the norm in the variation of constants formula yields
\begin{equation*}
\big\| E_0(t) \big\|_\infty  \le C_S\, \big\| E_0 (0) \big\|_\infty  + \sum_{k=1}^d h_k^4 \int_0^t C_S\,
\big\|  \zeta^{(k)} (s) \big\|_\infty \, \d s.
\end{equation*}
Since $E(0)=0$, we have $\| E_0(0) \|_\infty =\bigo (h^4 )$ with $h=\max_{k=1}^d h_k$.
Consequently, $\| E_0(t) \|_\infty = \bigo (h^4)$ holds on finite time intervals and, by definition of $E_0(t)$,
also $E(t)= \bigo (h^4)$. This completes the proof of Theorem~\ref{thm:conv-max}, provided that
we can justify the assumption \eqref{semigroup-bound}.

\subsection{Resolvent bound for $D_{xx}$}
\label{sect:resolvent}

An essential ingredient for the proof of the semigroup bound \eqref{semigroup-bound}
is a resolvent bound for the $m$-dimensional matrix $D_{xx}$ of \eqref{Dxx-matrix}.

\begin{lemma}\label{lem:main}
Let $\theta_0\in\bigl(\pi/2, 2 \arccos (1/3)\bigr)$, and $m\ge 5$.
Then, for every $s\in\Sigma_{\theta_0}=\{s\in\C\setminus\{0\}: |\arg s|\le\theta_0\}$
the matrix $sI-D_{xx}$ is invertible and
\[
\big\|(sI-D_{xx})^{-1}\big\|_\infty\le\frac{K}{|s|}, \qquad K:=\frac{3}{3\cos(\theta_0/2)-1}.
\]
Moreover, the eigenvalues of the matrix $D_{xx}$ are real and negative.\\
Note that the resolvent bound holds with a constant $K$ independent of $h$ (i.e.\ of $m$).
\end{lemma}

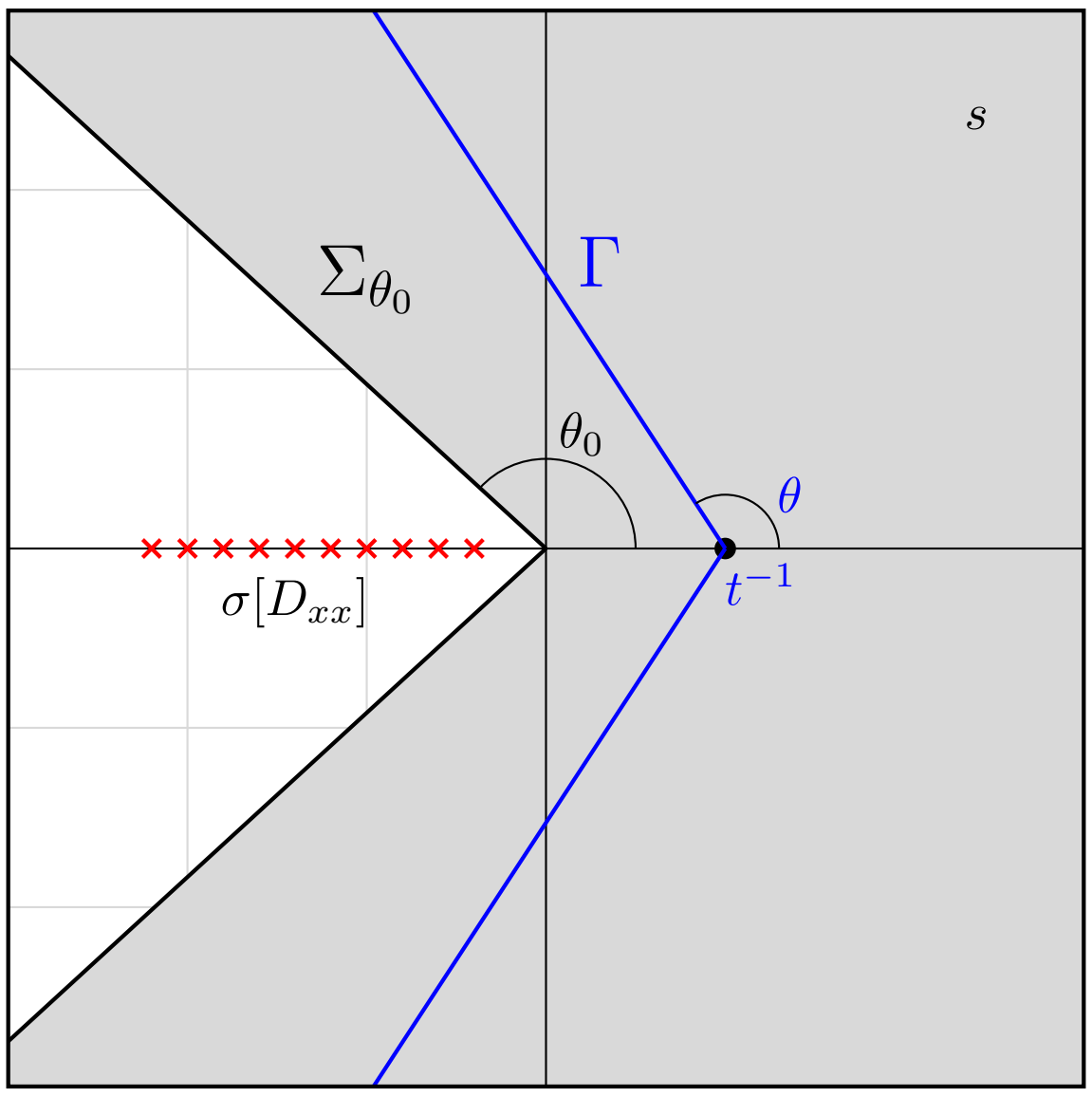
\begin{figure}[h]
\begin{center}
\begin{tikzpicture}[x=0.025cm, y=0.025cm]
  \pgfmathsetmacro{\thetaDeg}{2.15 * 180 / pi} 
  \pgfmathsetmacro{\thetaZeroDeg}{2.4 * 180 / pi}
  \pgfmathsetmacro{\Rinf}{600}
  \begin{scope}
    \clip (-150,-150) rectangle (150,150);
    \fill[black!15] (0,0) -- (-\thetaZeroDeg:\Rinf) arc (-\thetaZeroDeg:\thetaZeroDeg:\Rinf) -- cycle;
    \draw[gray!30, thin] (-150,-150) grid[step=50] (150,150);
    \draw[black] (-150,0) -- (150,0);
    \draw[black] (0,-150) -- (0,150);
    \foreach \x in {-110,-100,...,-20} {
      \draw[red, thick] (\x-2.5, -2.5) -- (\x+2.5, 2.5);
      \draw[red, thick] (\x-2.5, 2.5) -- (\x+2.5, -2.5);
    }
    \fill[black] (50,0) circle (3);
    \draw[black, thick] (0,0) -- ++(\thetaZeroDeg:\Rinf);
    \draw[black, thick] (0,0) -- ++(-\thetaZeroDeg:\Rinf);
    \draw[blue, thick] (50,0) -- ++(\thetaDeg:\Rinf);
    \draw[blue, thick] (50,0) -- ++(-\thetaDeg:\Rinf);
    \draw[black] (50,0) + (0:15) arc (0:\thetaDeg:15);
    \draw[black] (0,0) + (0:25) arc (0:\thetaZeroDeg:25);
    \node at (-70, -15) {$\sigma[D_{xx}]$};
    \node[blue] at (60, -10) {$t^{-1}$};
    \node at (-50, 75) {\Large $\Sigma_{\theta_0}$};
    \node[blue] at (15, 80) {\Large $\Gamma$};
    \node[blue] at (68, 15) {$\theta$};
    \node at (10, 32) {$\theta_0$};
  \end{scope}
  \draw[black, thick] (-150,-150) rectangle (150,150);
     \node at (120, 120) {$s$};
\end{tikzpicture}
\end{center}
\vspace{-4mm}
\caption{Illustration of the situation in Lemma~\ref{lem:main}. The curve $\Gamma$ is the
one of the proof of \eqref{sg-Dxx}.\label{fig:sigma}}
\end{figure}

\begin{proof}
The proof of Lemma~\ref{lem:main} is in two steps. We first write the matrix
$D_{xx}$ as perturbation of the $m$-dimensional matrix $T=\mathrm{tridiag}\,(1,-2,1)$,
which corresponds to the standard second-order difference approximation.
In the second step we conclude with a Neumann series argument, considering the sharp sectorial resolvent bound for
$T$ of \cite[Lemma 4.1]{GHH-BIT2021}.

\smallskip
With the projector $P=\mathrm{diag}\,(0,1,\dots,1,0)$ onto the $2$nd to $(m-1)$th components, we have
\begin{equation}\label{TPT}
h^2 D_{xx} = WT ,\qquad W:=I-\frac1{12}\,PT \qquad\hbox{and} 
\qquad T D_{xx}T^{-1} = \frac 1{h^2} \Bigl( T - \frac 1{12}\, TPT \Bigr) .
\end{equation}
Indeed, the first and last lines of $h^2D_{xx}$ and $T$ are identical, and for 
$2\le i\le m-1$ we have
\[
(WTu)_i=(Tu)_i-\frac1{12}(T^2u)_i
=\frac1{12}\Bigl(-u_{i-2}+16u_{i-1}-30u_i+16u_{i+1}-u_{i+2}\Bigr)=h^2(Du)_i .
\]
The second identity is an immediate consequence of the first one, and shows that $D_{xx}$ is similar to
a symmetric matrix. This proves that the eigenvalues of $D_{xx}$ are real. They are negative, because
$\mu_2 (D_{xx}) < 0$.

In the following we prove that the matrix $W$ is close to the identity and we have the bounds
\begin{equation}\label{W-bounds}
\big\|W^{-1}\big\|_\infty\le1\qquad\hbox{and} \qquad \big\|W^{-1}-I\big\|_\infty\le\frac13 .
\end{equation}
Since the rows $1$ and $m$ of $PT$ vanish, we have $(Wv)_i=v_i$ for $i\in\{1,m\}$.
For $2\le i\le m-1$ it holds $(PTv)_i=v_{i-1}-2v_i+v_{i+1}$,
so that $(Wv)_i=\tfrac76v_i-\tfrac1{12}(v_{i-1}+v_{i+1})$.
For a given vector $v$ choose the index~$i$ with $|v_i|=\|v\|_\infty$. If $i\in\{1,m\}$, then $|(Wv)_i|=\|v\|_\infty$. Otherwise
$|(Wv)_i|\ge\frac76|v_i|-\frac1{12}(|v_{i-1}|+|v_{i+1}|)\ge(\frac76-\frac16)\|v\|_\infty=\|v\|_\infty$.
Since the absolute value of one component of $Wv$ is $\ge \|v\|_\infty$, we have
$\|Wv\|_\infty\ge\|v\|_\infty$ for all $v$. Consequently, $W$ is invertible,
and $\|W^{-1}w\|_\infty\le\|w\|_\infty$ for all $w$, so that $\|W^{-1}\|_\infty\le1$.
The second bound of \eqref{W-bounds} follows from $W^{-1}-I=W^{-1}(I-W)$, because 
$\|I-W\|_\infty=\|PT\|_\infty /12\le 1/3$.

\smallskip
The idea of the second part of the proof is to reduce the computation of the resolvent of $D_{xx}$
to that of~$T$. We let $z=h^2s$, so that $h^2(sI-D_{xx})= (z-WT)$. We factorize this matrix as
\[
zI-WT = W(zI-T)(I+ R)\qquad\hbox{with}\qquad  R=z (zI-T)^{-1} (W^{-1} -I) .
\]
We now use the fact that for $\theta\in[0,\pi)$, and $z\in\C\setminus\{0\}$ with $|\arg z|\le\theta$,
(see \cite[Lemma 4.1]{GHH-BIT2021})
 \[
\big\|(zI-T)^{-1}\big\|_\infty\le\frac{1}{|z|\cos(\theta/2)}.
\]
Using this resolvent bound for $T$ together with \eqref{W-bounds} yields
\[
\|R\|_\infty\le\|z(zI-T)^{-1}\|_\infty\,\|W^{-1}-I\|_\infty\le\frac1{\cos(\theta_0/2)}\cdot\frac13=:q<1,
\]
where we choose $\theta_0 \in (0,\pi)$ such that $\cos(\theta_0/2)>\frac13$.
Hence $I+R$ is invertible (Neumann series) with $\|(I+ R)^{-1}\|_\infty\le 1/(1-q)$, and we have
$(zI-WT)^{-1}=(I+R)^{-1}(zI-T)^{-1}W^{-1}$, so that
\[
\big\|(zI-WT)^{-1}\big\|_\infty\le\frac1{1-q}\cdot\frac{1}{|z|\cos(\theta_0/2)}\cdot1=\frac{3}{3\cos(\theta_0/2)-1}\cdot\frac1{|z|}=\frac K{|z|}.
\]
Consequently, since $sI-D_{xx}=h^{-2}(zI-WT)$, we obtain
\[
\big\|(sI-D_{xx})^{-1}\big\|_\infty=h^2\big\|(zI-WT)^{-1}\big\|_\infty\le\frac{h^2K}{|z|}=\frac{K}{|s|},
\]
where $K$ depends only on $\theta_0$, but not on $h$ or $m$. 
\end{proof}

\subsection{Maximum norm semigroup bound}
\label{sect:semigroup}

We are now prepared to prove the bound \eqref{semigroup-bound}. Since the matrix
$D$ of \eqref{DDD} is a sum of pairwise commuting matrices, so that
$\exp (tD) = \exp (tD^{(1)})\cdot\ldots \cdot \exp (tD^{(d)})$, and the identities $\exp (I\otimes A)=I\otimes \e^A$ and
$\exp (A\otimes I)  = \e^A\otimes I$ hold, we have
\begin{equation}\label{eq:kronecker_product_exp}
\e^{tD} = \e^{t D_{x_1, x_1}}  \otimes \e^{t D_{x_2, x_2}}  \otimes \ldots \otimes \e^{t D_{x_d, x_d}}.
\end{equation}
Moreover, the induced matrix infinity norm of the Kronecker product of two matrices equals the product of their individual infinity norms, so that
\begin{equation}\label{eq:norm_factorization}
\big\|\e^{tD}\big\|_\infty = \big\|\e^{t D_{x_1, x_1}}\big\|_\infty \cdot \big\|\e^{t D_{x_2, x_2}}\big\|_\infty \cdot\ldots
\cdot \big\|\e^{t D_{x_d, x_d}}\big\|_\infty .
\end{equation}
Therefore it is sufficient to consider the $1$-dimensional case and to prove that
\begin{equation}\label{sg-Dxx}
\big\| \e^{tD_{xx}}\big\|_\infty \le  C_1 \quad \hbox{for ~~}  t \ge 0 ,
\end{equation}
where $C_1$ is independent of the spatial grid. This then proves \eqref{semigroup-bound} with
$C_S = C_1^d$.

For $t=0$ it is clear that $\|e^{t D_{xx}}\|_\infty=1$. Let $t>0$ be fixed. We express the matrix exponential via the Dunford-Taylor (Cauchy) contour integral
\begin{equation*}
    \e^{t D_{xx}} = \frac{1}{2\pi \iu} \int_{\Gamma} \e^{st} (sI - D_{xx})^{-1} \, \d s ,
\end{equation*}
where the infinite V-contour $\Gamma = \Gamma_+ \cup \Gamma_- \subset \Sigma_{\theta_0}$
is parameterized by $s(\rho) = t^{-1} + \rho \,\e^{\pm  \iu \theta}$ for $\rho \ge 0$ and a fixed $\theta \in (\pi/2, \theta_0)$
(see Figure~\ref{fig:sigma}).
Since $\theta < \theta_0$, the contour $\Gamma$ lies entirely within the resolvent sector $\Sigma_{\theta_0}$.
By Cauchy's Integral Theorem, $\Gamma$ can be viewed as the limiting contour of closed curves enclosing the
spectrum $\sigma(D_{xx}) \subset \mathbb{C} \setminus \Sigma_{\theta_0}$ as the closing radius tends to infinity,
where the integrand vanishes exponentially. Taking the norm inside the integral and using Lemma~\ref{lem:main} yields
\begin{equation*}
    \|\e^{t D_{xx}}\|_\infty \le \frac{1}{2\pi} \int_{\Gamma} |\e^{st}| \|(sI - D_{xx})^{-1}\|_\infty \, |\d s| \le 
    \frac{K}{2\pi} \int_{\Gamma} \frac{|\e^{st}|}{ |s|} \, |\d s|  .
\end{equation*}
Along $\Gamma$, we have that $\text{Re}(s) = t^{-1} + \rho \cos\theta$ (note that $\cos\theta <0$)
and $|\text{Im}(s)| = \rho \sin\theta$.
This shows that $|\e^{st}| = \e^{1 + t\rho\cos\theta }$, and $|\d s| = \d \rho$, as well as
$|s| \ge t^{-1} \sin\theta$, which is the minimal distance
 of the origin to $\Gamma$.
Substituting these bounds into the integral yields
\begin{equation*}
     \|\e^{t D_{xx}}\|_\infty \le \frac{K}{\pi \sin\theta} \int_0^\infty \e^{1 + t\rho \cos\theta   } \, t \, \d\rho
      = \frac{\e\, K}{\pi \sin\theta} \int_0^\infty \e^{u \cos\theta }  \, \d u  = \frac{2\,\e\, K}{\pi \sin (2\theta -\pi )} 
      =:C_1
\end{equation*}
by applying the substitution $u = \rho\, t$. This proves the bound \eqref{sg-Dxx} .

\end{document}